\documentclass[11pt,a4paper]{article}

\usepackage[T1]{fontenc}
\usepackage[british]{babel}
\usepackage{lmodern}
\usepackage{microtype}
\usepackage[a4paper,margin=30mm]{geometry}
\usepackage{xcolor}
\usepackage{comment}

\usepackage{amsmath,amssymb,amsthm,mathtools}
\numberwithin{equation}{section}

\usepackage[round,authoryear]{natbib}
\usepackage[hidelinks]{hyperref}
\usepackage[capitalise,noabbrev]{cleveref}

\newtheorem{theorem}{Theorem}[section]
\newtheorem{proposition}[theorem]{Proposition}
\newtheorem{lemma}[theorem]{Lemma}
\newtheorem{corollary}[theorem]{Corollary}
\theoremstyle{definition}

\newtheorem{example}[theorem]{Example}
\theoremstyle{remark}

\newcommand{\cC}{\mathcal C}
\newcommand{\cF}{\mathcal F}
\newcommand{\cG}{\mathcal G}
\newcommand{\cL}{\mathcal L}
\newcommand{\cP}{\mathcal P}
\newcommand{\R}{\mathbb R}

\DeclareMathOperator{\conv}{conv}
\DeclareMathOperator{\supp}{supp}
\DeclareMathOperator{\relint}{relint}

\begin{document}

\begin{center}
    {\LARGE\bfseries Local Simultaneous True-Discovery Bounds\par}

    \vspace{1.2em}

    {\large
    Eugenio Clerico\textsuperscript{1}
    \qquad
    Hirofumi Ota\textsuperscript{2,3}
    \qquad
    Masaaki Imaizumi\textsuperscript{2,3}\par}

    \vspace{0.8em}

    {\small
    \textsuperscript{1}Department of Statistics,
    University of Oxford, United Kingdom\par
    \textsuperscript{2}Komaba Institute for Science,
    The University of Tokyo, Japan\par
    \textsuperscript{3}RIKEN Center for Advanced Intelligence Project,
    Japan\par}
\end{center}

\vspace{1em}

\begin{abstract}
We study simultaneous true-discovery bounds under query-dependent information restrictions, focusing on their relationship with closed testing and admissibility. We introduce global and local logical closures and establish a representation of locally admissible procedures through globally admissible closed-testing procedures in dominated statistical models. In a non-dominated e-value model allowing arbitrary dependence, we show that weighted closed testing and its localisation form complete classes and derive explicit geometric characterisations of global and local admissibility. Our results show, in particular, that global admissibility need not survive localisation and that locally admissible procedures need not be coherent.
\end{abstract}

\section{Introduction}
When testing multiple null hypotheses, a natural question is how many of these are false within a given subset. Simultaneous true-discovery bounds provide a way to tackle this problem by reporting, for every subset of hypotheses, a lower confidence bound on the number of false nulls, or \emph{true discoveries}, it contains \citep{genovese2006exceedance,goeman2011multiple}. Since these bounds hold simultaneously, they can be used to compare candidate subsets and guide their selection based on the observed data, while retaining the confidence guarantee for the selected subset \citep{blanchard2020posthoc}. In the usual formulation \citep{goeman2021only}, the bound for each subset may depend on the entire dataset, including observations associated with hypotheses outside that subset. In this paper, we investigate what changes when the information available for computing each bound depends on the specific subset being queried.

As a concrete example, consider an exploratory experiment collecting inexpensive measurements from a large collection of data sources. These measurements may reveal the presence of a phenomenon but be insufficient to investigate its structure or underlying mechanisms. A subsequent, substantially more expensive experiment will therefore examine richer data from only a limited subset of those sources. The preliminary study serves to guide the selection of this subset. Simultaneous true-discovery bounds can inform this choice by assessing how many sources within each candidate subset exhibit an effect. Since the subsequent experiment will rely only on the retained sources, it is useful to require that this assessment be supported by preliminary observations from those same sources, rather than from sources that will be excluded. This motivates restricting each bound to observations associated with its queried subset. The subset itself may still be selected using the full preliminary dataset, since the confidence guarantee holds simultaneously over all candidate subsets.

A direct and important instance of our framework is online multiple testing, where hypotheses and observations arrive sequentially and inference must respect the information available at each time. Recent work has investigated closed testing, admissibility and simultaneous true-discovery inference under these restrictions \citep{fischer2024online,fischer2024admissible}. However, information restrictions also naturally arise in other multiple-testing settings. In decentralised testing, agents rely on observations available locally or communicated by neighbouring agents \citep{ramdas2017qute}. Independent verification provides a further motivation: for example, the rejection criterion of self-consistent e-value procedures can be checked using only the e-values in the reported set, together with the original family size and nominal level \citep{wang2022false}. Further examples include asynchronous testing, where conflict sets account for unfinished experiments and dependencies \citep{zrnic2021asynchronous}, and dynamic closure, where new hypotheses arrive as evidence for existing ones continues to evolve \citep{deheide2026dynamic}.

The distinction between unrestricted and local inference is particularly important for \emph{admissibility}: whether a valid procedure can be uniformly improved by another valid procedure. In the unrestricted setting, a well-developed structural theory connects admissibility, closed testing, and coherence. Closed testing constructs simultaneous true-discovery bounds by combining tests of intersection hypotheses \citep{marcus1976closed,goeman2011multiple}. Its role extends beyond providing a construction: every admissible true-discovery procedure is closed, in the sense that it agrees quasi-surely with a closed-testing procedure \citep{goeman2021only}. An important ingredient in this theory is \emph{coherence}, which requires the reported bounds to respect elementary logical implications between different subsets. When every query can use the full data, these implications can always be exploited to strengthen a procedure without compromising validity, so coherence can be imposed without loss when studying admissibility.
Under information restrictions, however, a logically justified improvement need not be available at the query where it would have to be reported. For example, a query concerning two hypotheses may have enough joint evidence to certify two discoveries, even though neither singleton query can certify a discovery using only its own observation. Incorporating the joint conclusion into the singleton reports may then require information unavailable to those queries. Consequently, coherence need not be compatible with local admissibility, as already observed in online inference by \citet{fischer2024admissible}. This raises two natural questions:
\begin{enumerate}
    \item \emph{Structural representation.} To what extent can the connection between admissibility and closed testing be extended to settings with query-dependent information restrictions?
    \item \emph{Characterisation of admissibility.} Can we obtain explicit criteria to determine whether a given simultaneous true-discovery procedure is globally, or locally, admissible?
\end{enumerate}
The first question concerns the general structure of admissible procedures, independently of the specific statistical model, while obtaining an explicit answer to the second question typically requires exploiting the particular features of the model under consideration.

To address the structural question, we start by asking how far a procedure can be strengthened using the logical implications of its reported bounds. The usual closed-testing construction never worsens the bounds of a coherent procedure, but can weaken them when coherence is dropped. We therefore consider and analyse a \emph{global logical closure}, closely related to the optimal interpolation bound of \citet{blanchard2020posthoc}, which gives the smallest closed-testing procedure dominating the original procedure. An unrestricted admissible procedure must therefore agree quasi-surely with its global closure. Since the global closure may use reports unavailable at the query being answered, we define a \emph{local logical closure} that uses only accessible reports and preserves every original bound. We give sufficient conditions for the two closures to agree quasi-surely, in which case a locally admissible procedure is closed. Under a model domination assumption, we also investigate what happens when these closures differ, showing that every local procedure is dominated by the greatest local minorant of a globally admissible closed-testing procedure. At each query, this minorant gives the strongest bound based on the available information that stays below the corresponding closed-testing bound. Thus, under domination, closed testing still provides a representation of locally admissible procedures: every such procedure can be obtained, up to quasi-sure equality, by \emph{localising} a globally admissible closed-testing procedure.

To tackle the second question, that of explicitly characterising admissibility, we need to move beyond the general structural theory. Indeed, neither logical closure nor closedness guarantees admissibility, since further improvements may be possible depending on the statistical model. As a matter of fact, although our results under domination characterise local admissibility, they presuppose knowledge of which closed-testing procedures are globally admissible in the model under consideration and thus do not provide a fully satisfactory answer. This motivates us to consider a setup in which the structure of the null hypotheses can be exploited to obtain explicit admissibility criteria. Specifically, we consider a statistical model considered in several recent studies on multiple testing \citep{wang2022false,vovk2023confidence,xu2025bringing,sun2026admissibility}, in which the evidence for each hypothesis is summarised by an \emph{e-value}.
An e-value is the realised value of an \emph{e-variable}, a non-negative random variable whose expectation under its null hypothesis is at most one. E-values have found a growing range of applications in multiple testing, in part because they allow evidence to be combined in simple ways that remain valid under arbitrary dependence \citep{vovk2021evalues}. Examples include e-BH for false discovery rate control \citep{wang2022false}, e-Bonferroni for familywise error control \citep{hartog2025familywise}, and procedures providing simultaneous true-discovery bounds \citep{vovk2023confidence}. In our setting, we study admissibility when the data are available to the procedure only through one e-value per hypothesis. Specifically, as in \citet{xu2025bringing,sun2026admissibility}, we consider a model in which the null hypotheses impose only the defining marginal expectation constraints. When imposing information restrictions, we do so by requiring that each query use only a prescribed subset of the observed e-values. Motivated by complete-class results for constrained e-variables \citep{clerico2024optimal, larsson2026constraints} and e-merging functions \citep{wang2025merging, clerico2026merging}, we show that weighted closed-testing procedures and their localisations form complete classes for unrestricted and local inference, respectively. We then give \emph{exact geometric characterisations} of global and local admissibility in terms of the weights defining these procedures.

Our results relate to the structural theory of simultaneous true-discovery inference \citep{goeman2021only} and its extensions to online information restrictions \citep{fischer2024online,fischer2024admissible}. The global logical closure has an equivalent formulation as the optimal interpolation bound of \citet{blanchard2020posthoc}, expressed in terms of true discoveries. We study how such logical improvements and closed-testing representations interact with query-dependent information restrictions, without imposing coherence. In the e-value setting, \citet{xu2025bringing} develop a general closure principle for expected-loss criteria, encompassing FDR and tail criteria, and obtain weighted representations under additional measurability conditions. \citet{sun2026admissibility} establish admissibility and complete-class results for FDR-controlling e-value procedures. Our e-value results concern simultaneous true-discovery bounds at a fixed confidence level, with both unrestricted and coordinate-restricted information. Finally, we remark that, unlike the admissibility characterisation of \citet[Section~8]{goeman2021only}, which assumes monotonicity across testing families, our characterisations concern a fixed family of hypotheses.

\section{Setup and notation}
\label{sec:setup}

Let $(\Omega,\cF)$ be a measurable space, and let $\cP$ be a statistical model, namely a non-empty family of probability measures on $(\Omega,\cF)$. Fix a non-empty finite set $A$, whose elements we call indices. For each index $i\in A$ we consider a null hypothesis $H_i\subseteq\cP$, and for every $N\subseteq A$ we define
$$H_N=\bigcap_{i\in N}H_i,$$
with the convention $H_\emptyset=\cP$. For each $P\in\cP$, let
$$N^P=\{i\in A:P\in H_i\}$$
denote the set of true null hypotheses under $P$. Its complement $A\setminus N^P$ is the set of false null hypotheses, or \emph{true discoveries}.

Throughout the paper, we fix a significance level $\alpha\in(0,1)$. A \emph{simultaneous true-discovery bound} (STDB) is a family $d=(d_I)_{I\subseteq A}$ of measurable maps
$d_I:\Omega\to\{0,\ldots,|I|\}$
satisfying
\begin{equation}
\label{eq:stdb-validity}
P\left(d_I\leq|I\setminus N^P|\text{ for all }I\subseteq A\right)\geq1-\alpha
\end{equation}
for every $P\in\cP$. Thus, with probability at least $1-\alpha$, the bound $d_I$ does not exceed the number of true discoveries in $I$, simultaneously for all $I\subseteq A$. Crucially, the simultaneous nature of this guarantee allows for post-hoc selection: even if a subset of hypotheses is chosen after observing the data, we still have a valid $(1-\alpha)$ lower confidence bound on the number of true discoveries it contains.

We compare procedures using quasi-sure domination. An event is said to hold $\cP$-\emph{quasi-surely} ($\cP$-q.s.) if it has probability one under \textit{every} $P\in\cP$. For two STDBs $d$ and $d'$, we write $d\preceq_{\cP}d'$
if $d_I\leq d'_I$ for every $I\subseteq A$, $\cP$-q.s. We write $d=_{\cP}d'$ when both procedures dominate each other, which also means that $d_I=d'_I$, $\cP$-q.s., for every $I\subseteq A$. We write $d\prec_{\cP}d'$ for \emph{strict} domination, meaning that $d\preceq_{\cP}d'$ and there exist $P\in\cP$ and $I\subseteq A$ such that $P(d_I<d'_I)>0$.
An STDB is \emph{admissible} if no other STDB strictly dominates it.

In the classical framework \citep{goeman2011multiple,goeman2021only}, each bound $d_I$ of a STDB may depend on the entire observation, regardless of the queried set $I$. In this paper, we explicitly consider settings in which the information available for answering a query is restricted and may depend on the queried set. To formalise this, we associate with each $I\subseteq A$ a sub-$\sigma$-field $\cF_I\subseteq\cF$, representing the information available when answering query $I$. An STDB $d$ is called \emph{local} if $d_I$ is $\cF_I$-measurable for every $I\subseteq A$. Our main interest is in admissibility under these information restrictions. We call a local STDB \emph{locally admissible} if it is not strictly dominated by any other local STDB. Unlike unrestricted admissibility,  local admissibility only considers improvements that respect the information available for each query.

The information restrictions that we introduce encompass several concrete settings. Moreover, the unrestricted case is also recovered, by taking $\cF_I=\cF$ for every $I\subseteq A$, in which case local and global admissibility coincide.

\begin{example}[Online testing with a finite horizon]
\label[example]{ex:online-information}
Let $A=\{1,\ldots,m\}$, where $m$ is a fixed finite horizon, and let $(\widehat{\cF}_t)_{t=0}^m$ be a filtration of sub-$\sigma$-fields of $\cF$, with $\widehat{\cF}_t$ representing the information available at time $t$. Set $\cF_I=\widehat{\cF}_{\max I}$ for non-empty $I$, and $\cF_\emptyset=\widehat{\cF}_0$. Then the bound $d_I$ must be determined from the information available when the last hypothesis in $I$ arrives. It may use earlier observations associated with indices outside $I$, but cannot use observations arriving later. This is the finite-horizon version of the online measurability requirement studied by \citet{fischer2024online} and \citet{fischer2024admissible}.
\end{example}

\begin{example}[Coordinate information restrictions]
\label[example]{ex:query-statistics}
Suppose that each hypothesis $H_i$ has an associated statistic $T_i$. Given a map $S:2^A\to 2^A$, take $\cF_I=\sigma(T_j:j\in S(I))$. Thus, each query has access to a prescribed subset of the statistics. We study in instance of this information structure in detail in Section~\ref{sec:evalues}, under the e-value model. A natural special case is $S(I)=I$, where each bound can use only the statistics associated with the queried hypotheses. In particular, each singleton bound $d_{\{i\}}$ uses only $T_i$.\end{example}

\begin{example}[Decentralised information]
\label[example]{ex:decentralised-information}
Suppose that the statistics $(T_i)_{i\in A}$ are held by separate agents. For each $i$, let $B_i\subseteq A$ be the fixed set of indices whose statistics agent $i$ can access after communication. If a query $I$ is answered using the information pooled by its agents, the corresponding restriction is $\cF_I=\sigma(T_j:j\in\bigcup_{i\in I}B_i)$. Thus, a bound may use observations outside the queried set, but only those accessible through the prescribed communication structure. \citet{ramdas2017qute} use this type of information restriction for decentralised FDR control, with each agent testing its local hypotheses using its own $p$-values and information communicated by neighbouring agents.
\end{example}

\begin{example}[Interactive masking]
\label[example]{ex:masking-information}
The STAR procedure of \citet[Section~2.1]{lei2021general} uses partially masked $p$-values to guide the selection of a candidate rejection set by progressively removing hypotheses from a candidate set. For each hypothesis, let $p_i$ be its $p$-value and write $g(p_i)=\min\{p_i,1-p_i\}$. With fixed covariates, the information available when the candidate set is $I$ is
$$\cF_I=\sigma\left((g(p_i))_{i\in A},(p_i)_{i\in A\setminus I},\sum_{i\in I}\mathbf 1_{\{p_i\geq1/2\}}\right)\,.$$
Thus, the analyst observes masked $p$-values throughout, full $p$-values outside $I$, and an aggregate count within $I$.
\end{example}

\section{Closed testing and coherence}
\label{sec:closed-testing}

Closed testing is a standard approach to constructing simultaneous true-discovery bounds \citep{goeman2011multiple}. For each $N\subseteq A$, let $\psi_N:\Omega\to\{0,1\}$ be a level-$\alpha$ test of the intersection hypothesis $H_N$, with $\psi_\emptyset\equiv0$. The corresponding closed-testing procedure is defined by
\begin{equation}
\label{eq:closed-testing}
d_I^\psi=\min_{N:\psi_N=0}|I\setminus N|\,,
\end{equation} for every $I\subseteq A$.
This  is a valid STDB. Indeed, fix any $P\in\cP$. Then the null $H_{N^P}$ is true and, with probability at least $1-\alpha$, the test $\psi_{N^P}=0$. On this non-rejection event, $d_I^\psi\leq|I\setminus N^P|$ for every $I\subseteq A$. Hence, the simultaneous validity condition \eqref{eq:stdb-validity} is satisfied.
We call an STDB $d$ \emph{closed} if $d=_{\cP}d^\psi$ for some family $\psi$ of valid intersection tests.

A major appeal of closed testing is that it can be used not only to construct valid STDBs, but also to improve existing ones. To see how, given an arbitrary STDB $d$, consider the intersection tests $\phi_N^d=\mathbf 1_{\{d_N>0\}}$, which reject $H_N$ whenever $d$ reports at least one true discovery in $N$. These tests are valid at level $\alpha$ by the simultaneous validity of $d$. Under suitable conditions, applying closed testing to the tests $\phi^d$ yields a procedure $\cC d=d^{\phi^d}$ that dominates $d$, preserving all its conclusions while potentially providing stronger bounds. This is the case, in particular, when $d$ is \emph{coherent}. Coherence requires that the bounds reported for different subsets respect their logical implications. In particular, a bound for a set must account for the conclusions already drawn about its subsets, while a bound for a subset must be consistent with the conclusions drawn about larger sets. Formally, an STDB $d$ is coherent if, for every pair $I\subseteq J$ of subsets of $A$,
\begin{equation}
\label{eq:coherence}
d_I+d_{J\setminus I}\leq d_J\leq d_I+|J\setminus I|
\end{equation}
holds $\cP$-quasi-surely. Every closed STDB is coherent, since each $d^\psi$ satisfies \eqref{eq:coherence} pointwise \citep{goeman2021only}. To see this, fix $I\subseteq J$. For every $N$ such that $\psi_N=0$, we have $|J\setminus N|=|I\setminus N|+|(J\setminus I)\setminus N|\geq d_I^\psi+d_{J\setminus I}^\psi$. Taking the minimum over such $N$ gives the first coherence inequality. For the second, choose $N$ attaining the minimum defining $d_I^\psi$. Then $d_J^\psi\leq|J\setminus N|\leq d_I^\psi+|J\setminus I|$.

As a matter of fact, coherence is stronger than necessary for $\cC d$ to dominate $d$. A weaker condition, which we call \emph{weak coherence}, is both necessary and sufficient. 
We say that an STDB $d$ is \emph{weakly coherent} if, for every $J$ and $N$ subsets of $A$, the implication $$d_N=0\quad\Longrightarrow\quad d_J\leq|J\setminus N|$$ holds $\cP$-quasi-surely. In other words, whenever $d_N=0$, all the reported bounds are compatible with the possibility that every hypothesis in $N$ is true.

\begin{lemma}
\label[lemma]{lem:weak-coherence}
For any STDB $d$, we have $d\preceq_{\cP}\cC d$ if and only if $d$ is weakly coherent. Moreover, every coherent STDB is weakly coherent, and $d$ is closed if and only if $d=_{\cP}\cC d$.
\end{lemma}

\begin{proof}
By definition, $(\cC d)_I$ is the minimum of $|I\setminus N|$ over all $N$ such that $d_N=0$. Hence, $d\preceq_{\cP}\cC d$ is equivalent to weak coherence.

If $d$ is coherent, then $d_I\leq d_{I\cup N}\leq d_N+|I\setminus N|$ for every $I,N\subseteq A$, $\cP$-quasi-surely. In particular, $d_N=0$ implies $d_I\leq|I\setminus N|$, proving weak coherence.

Finally, suppose that $d$ is closed and choose valid intersection tests $\psi$ with $d=_{\cP}d^\psi$. Since $d$ is coherent, the preceding argument gives $d\preceq_{\cP}\cC d$. On the other hand, $\phi_N^{d^\psi}\leq\psi_N$ for every $N$, and hence $\phi_N^d\leq\psi_N$ $\cP$-quasi-surely. It follows that $\cC d\preceq_{\cP}d^\psi=_{\cP}d$, proving the desired equality. The converse is immediate, since $\cC d$ is itself a closed-testing procedure.
\end{proof}

In the classical setting, where the full data are available for every query, restricting attention to coherent STDBs entails no loss of admissibility. Indeed, every STDB can be dominated by a coherent procedure, so every admissible STDB must itself be coherent \citep{goeman2021only}. Coherence is therefore a natural restriction when studying admissibility. However, this is no longer necessarily the case for local STDBs. In particular, the coherence inequalities may require a bound for one subset to incorporate conclusions obtained using information that is only available for another subset. The following example shows that local admissibility need not imply even weak coherence.

\begin{example}
\label[example]{ex:local-incoherence}
Let $A=\{1,2\}$, $\alpha=1/4$, and $\Omega=\{0,1\}^2$, with coordinate maps $X_1$ and $X_2$, and information restrictions $\cF_I=\sigma(X_i:i\in I)$. Let $P_0$ be the uniform distribution on $\Omega$, and let $P_1=\delta_{(0,1)}$, $P_2=\delta_{(1,0)}$, and $P_3=\delta_{(1,1)}$. Consider the model $\cP=\{P_0,P_1,P_2,P_3\}$, with null hypotheses $H_1=\{P_0,P_1\}$ and $H_2=\{P_0,P_2\}$. Define a local STDB $d$ by $d_{\{1\}}=d_{\{2\}}=0$ and $d_A=2\mathbf 1_{\{(X_1,X_2)=(1,1)\}}$. This procedure is valid, since it can violate the simultaneous guarantee only under $P_0$, on an event of probability $1/4=\alpha$. It is also locally admissible. Indeed, any non-zero singleton bound based only on its corresponding coordinate would be positive on an event of $P_0$-probability at least $1/2>\alpha$, while increasing $d_A$ at any other point would also violate validity under $P_0$. Nevertheless, at $(1,1)$ we have $d_{\{1\}}=0$ and $d_A=2>|A\setminus\{1\}|$, violating weak coherence.
\end{example}
\section{Logical closures}
\label{sec:closures}

\subsection{Global logical closure}
As discussed in the previous section, applying closed testing to the tests $\phi^d$ does not necessarily improve an arbitrary STDB $d$. Such an improvement is guaranteed under (weak) coherence. Yet, while restricting attention to coherent procedures entails no loss of admissibility in the classical unrestricted setting, neither coherence nor weak coherence need be appropriate for local STDBs, as showcased by \cref{ex:local-incoherence}. We therefore seek a closed-testing construction that improves any STDB, without imposing either condition. We first develop this construction in the unrestricted setting, then discuss how it can be adapted to preserve locality.

The key observation is that the tests $\phi_N^d$ only use the bound reported for $N$, whereas conclusions about other subsets may also provide evidence against $H_N$. Indeed, if all hypotheses in $N$ were true, the number of true discoveries in any $I\subseteq A$ could not exceed $|I\setminus N|$. Thus, whenever $d_I>|I\setminus N|$ for some $I\subseteq A$, the reported bound contradicts $H_N$, regardless of the value of $d_N$. This suggests constructing intersection tests that reject $H_N$ whenever any of the bounds reported by $d$ contradicts it. Specifically, define for any $N\subseteq A$
\begin{equation}\label{eq:canonical-tests}\varphi_N^d=\mathbf 1_{\{\exists I\subseteq A:\ d_I>|I\setminus N|\}}\,.\end{equation}
These tests are valid at level $\alpha$. Indeed, for any $P\in H_N$, simultaneous validity of $d$ ensures that, with probability at least $1-\alpha$, we have $d_I\leq|I\setminus N^P|\leq|I\setminus N|$ for every $I\subseteq A$, and $\varphi_N^d$ does not reject on this event. Notice also that $\varphi_\emptyset^d\equiv0$. We can therefore apply closed testing to $\varphi^d$, obtaining the following construction.

For any STDB $d$, its \emph{global logical closure} is the closed-testing procedure $\cG d=d^{\varphi^d}$. Equivalently, we can write
\begin{equation}\label{eq:global-closure}(\cG d)_I=\min_{\substack{N\subseteq A:\\ d_U\leq|U\setminus N|\ \forall U\subseteq A}}|I\setminus N|\,.\end{equation}
In other words, the configurations appearing in the minimum are precisely those that are not contradicted by any of the bounds reported by $d$. Thus, $(\cG d)_I$ is the largest lower bound on the number of true discoveries in $I$ that can be deduced from these bounds alone. In this sense, $\cG d$ captures all the logical implications of the reported bounds, without exploiting additional properties of the statistical model. Clearly, $\cG d$ is a valid STDB. We remark that this construction is equivalent to the optimal interpolation bound of \citet[Section~2.2]{blanchard2020posthoc}, applied to the reference family $(U,|U|-d_U)_{U\subseteq A}$ and expressed as a lower bound on true discoveries.

The following proposition explicitly establishes that $\cG d$ always improves upon $d$.

\begin{proposition}
\label[proposition]{prop:global-closure}
For every STDB $d$, its global logical closure $\cG d$ satisfies $d\leq\cG d$ pointwise. More precisely, $\cG d$ is the smallest (up to $\cP$-quasi-sure equivalence) closed STDB dominating $d$. Moreover, the operator $\cG$ is monotone and idempotent, both pointwise and up to $\cP$-quasi-sure equality. In particular, $d=_{\cP}\cG d$ if and only if $d$ is closed.
\end{proposition}

\begin{proof}
If $\varphi_N^d=0$, then $d_I\leq|I\setminus N|$ for every $I\subseteq A$. Taking the minimum over all such $N$ immediately gives $d\leq\cG d$ pointwise.

Now let $c$ be a closed STDB satisfying $d\preceq_{\cP}c$, and choose valid intersection tests $\psi$ with $c=_{\cP}d^\psi$. On a common $\cP$-quasi-sure event, whenever $\psi_N=0$, we have $d_I\leq c_I=d_I^\psi\leq|I\setminus N|$ for every $I\subseteq A$. Thus $\varphi_N^d=0$, showing that $\varphi_N^d\leq\psi_N$ $\cP$-quasi-surely. Consequently, $\cG d\preceq_{\cP}d^\psi=_{\cP}c$, proving minimality.

Monotonicity follows directly from the definition of the tests $\varphi^d$: whenever $d\leq d'$ pointwise, we have $\varphi_N^d\leq\varphi_N^{d'}$ for every $N$, and hence $\cG d\leq\cG d'$. The same argument applies to quasi-sure domination and, in particular, shows that $\cG$ preserves quasi-sure equality.

To establish idempotence, observe that every closed-testing procedure $c=d^\psi$ satisfies $\cG c=c$ pointwise. Indeed, we already know that $c\leq\cG c$. Conversely, $\psi_N=0$ implies $c_I\leq|I\setminus N|$ for every $I$, so $\varphi_N^c\leq\psi_N$ and therefore $\cG c\leq c$. Since $\cG d$ is itself a closed-testing procedure, it follows that $\cG(\cG d)=\cG d$.

Finally, if $d=_{\cP}\cG d$, then $d$ is closed since $\cG d=d^{\varphi^d}$. Conversely, if $d$ is closed, choose $c=d^\psi$ with $d=_{\cP}c$. Preservation of quasi-sure equality gives $\cG d=_{\cP}\cG c=c=_{\cP}d$.
\end{proof}

We can now compare the global logical closure with the construction $\cC d$ from the usual closed testing procedure that we discussed in Section~\ref{sec:closed-testing}. Since $\phi_N^d\leq\varphi_N^d$ for every $N\subseteq A$, we always have $\cC d\leq\cG d$ pointwise. Moreover, the two procedures agree $\cP$-quasi-surely if and only if $d$ is weakly coherent. Indeed, under weak coherence, $\cC d$ is a closed-testing procedure dominating $d$, so the minimality of $\cG d$ gives $\cG d\preceq_{\cP}\cC d$. Conversely, if $\cC d=_{\cP}\cG d$, then $d\preceq_{\cP}\cC d$, which implies weak coherence by Lemma~\ref{lem:weak-coherence}. Combining \cref{lem:weak-coherence,prop:global-closure}, we also obtain that $d=_{\cP}\cC d=_{\cP}\cG d$ if and only if $d$ is closed. In particular, coherence guarantees that the two constructions agree $\cP$-quasi-surely, but not necessarily that they coincide with the original procedure.

The global logical closure combines the conclusions reported by $d$ across all queries. If $d$ is local, some of these conclusions may rely on information unavailable at the query being answered. Thus, although $\cG d$ dominates $d$, this improvement need not respect the prescribed information restrictions. In the next subsection, we restrict the construction to the reports accessible at each query, obtaining a local procedure that still dominates $d$.

\subsection{Local logical closure}
\label{sec:local-closure}

To obtain an analogue of the global logical closure that preserves locality, we restrict attention to the conclusions that are accessible when answering each query. For $U,I\subseteq A$, write $U\preceq I$ whenever $\cF_U\subseteq\cF_I$. If $d$ is local, then $d_U$ is $\cF_I$-measurable whenever $U\preceq I$.

For any local STDB $d$, we define its \emph{local logical closure} $\cL d$ by
\begin{equation}
\label{eq:local-closure}
(\cL d)_I=
\min_{\substack{N\subseteq A:\\
d_U\leq|U\setminus N|\ \forall U\preceq I}}
|I\setminus N|\,.
\end{equation}
In other words, the configurations appearing in the minimum are precisely those compatible with all reports directly accessible at query $I$. Thus, $(\cL d)_I$ is the largest lower bound on the number of true discoveries in $I$ that can be deduced from these available reports alone. Since these reports are all $\cF_I$-measurable, the resulting bound is also $\cF_I$-measurable and therefore preserves locality.

\begin{proposition}
\label[proposition]{prop:local-closure}
For every local STDB $d$, its local logical closure $\cL d$ is a valid local STDB satisfying $d\leq\cL d\leq\cG d$ pointwise. Moreover, $\cL$ is monotone with respect to both pointwise and quasi-sure domination, is idempotent pointwise, and preserves $\cP$-quasi-sure equality. Finally, $\cG(\cL d)=\cG d$ pointwise.
\end{proposition}

\begin{proof}
Fix $I\subseteq A$. Since every bound $d_U$ with $U\preceq I$ is $\cF_I$-measurable, so is $(\cL d)_I$. Moreover, $I\preceq I$, so every configuration $N$ in the minimum defining $(\cL d)_I$ satisfies $d_I\leq|I\setminus N|$. Hence $d_I\leq(\cL d)_I$.

To establish validity, fix $P\in\cP$. On the simultaneous validity event of $d$, the true-null set $N^P$ satisfies all the constraints defining $(\cL d)_I$, for every $I\subseteq A$. Consequently, $(\cL d)_I\leq|I\setminus N^P|$ simultaneously for all $I$, on an event of probability at least $1-\alpha$. Finally, every configuration compatible with all the reported bounds is also compatible with those available at query $I$, giving $\cL d\leq\cG d$.

Monotonicity follows directly from \eqref{eq:local-closure}, both pointwise and quasi-surely. Since only finitely many bounds enter each minimum, the same argument shows that $\cL$ preserves quasi-sure equality.

For idempotence, fix $I\subseteq A$ and let $N$ satisfy the constraints defining $(\cL d)_I$. For every $U\preceq I$, transitivity of $\preceq$ implies that $N$ also satisfies all the constraints defining $(\cL d)_U$. Hence $(\cL d)_U\leq|U\setminus N|$, so $N$ satisfies the constraints defining $(\cL(\cL d))_I$. The reverse implication follows from $d\leq\cL d$. Thus $\cL(\cL d)=\cL d$.

Finally, applying the monotone operator $\cG$ to $d\leq\cL d\leq\cG d$ and using its idempotence gives $\cG(\cL d)=\cG d$.
\end{proof}

In particular, every locally admissible STDB must satisfy $d=_{\cP}\cL d$, since otherwise $\cL d$ would provide a strict local improvement. As \cref{ex:local-incoherence} shows, a locally admissible STDB can fail weak coherence and hence need not be closed.

\subsection{Local versus global logical closure}

While the global logical closure uses all the conclusions reported by $d$, the local logical closure only uses those directly accessible at each query, and may therefore provide a weaker bound. We now ask under which conditions these restricted conclusions are nevertheless sufficient to recover all global logical implications.

We say that the information structure is \emph{monotone} if $\cF_I\subseteq\cF_J$ whenever $I\subseteq J$. Thus, enlarging a query does not reduce the information available for answering it. This property holds in the online and decentralised settings of \Cref{ex:online-information,ex:decentralised-information}. In the setting of \Cref{ex:query-statistics}, it holds whenever $S(I)\subseteq S(J)$ for all $I\subseteq J$, in particular when $S(I)=I$. Under monotonicity, weak coherence is sufficient to ensure that all global logical implications can be recovered locally.
\begin{proposition}
\label[proposition]{prop:local-global-equality}
Suppose that the information structure is monotone. If $d$ is a local, weakly coherent STDB, then $\cL d=_{\cP}\cG d$. 
\end{proposition}

\begin{proof}
We already know that $\cL d\leq\cG d$ pointwise. Fix $P\in\cP$ and work on a probability-one event where all the weak-coherence implications hold simultaneously.

Fix $I\subseteq A$, and let $N$ be any configuration satisfying the constraints defining $(\cL d)_I$. Set $K=N\cap I$. Since $K\subseteq I$, monotonicity gives $\cF_K\subseteq\cF_I$, and hence $K\preceq I$. By the definition of local closure, $d_K\leq|K\setminus N|=0$, so $d_K=0$.

Weak coherence therefore implies $d_U\leq|U\setminus K|$ for every $U\subseteq A$. Thus $K$ is compatible with all the reported bounds, and consequently $(\cG d)_I\leq|I\setminus K|=|I\setminus N|$. Taking the
 minimum over all such $N$ gives $(\cG d)_I\leq(\cL d)_I$.

Since $P$ was arbitrary, the two procedures agree $\cP$-quasi-surely.
\end{proof}

Since coherence implies weak coherence, the proposition applies in particular to coherent local STDBs. Furthermore, if weak coherence holds pointwise, then the two closures agree pointwise.

Combining this result with \cref{prop:local-closure} yields a consequence for local admissibility.

\begin{corollary}
\label[corollary]{cor:local-closed-representative}
Under a monotone information structure, every locally admissible, weakly coherent STDB is closed.
\end{corollary}

\begin{proof}
If $d$ is locally admissible, then $d=_{\cP}\cL d$ by \cref{prop:local-closure}. Under the assumptions of the statement, \cref{prop:local-global-equality} gives $\cL d=_{\cP}\cG d$. Hence $d=_{\cP}\cG d$, so $d$ is closed by \cref{prop:global-closure}.
\end{proof}

In the finite-horizon online setting of \cref{ex:online-information}, the information structure is monotone. For any coherent local STDB $d$, \cref{prop:local-global-equality} and the results of the preceding subsection yield $\cL d=_{\cP}\cG d=_{\cP}\cC d$. To see the online representation explicitly, take $\psi_N=\max_{J\subseteq N}\phi_J^d$. These tests are local and increasing under inclusion. Coherence gives $\psi_N=\phi_N^d$ quasi-surely, so each test is valid. If $\psi_N=0$, then $\psi_{N\cap I}=0$ with $|I\setminus(N\cap I)|=|I\setminus N|$. The minimum defining $d_I^\psi$ can therefore be taken over subsets of $I$. Thus $d^\psi$ is local and $d^\psi=_{\cP}\cC d$. This recovers, in the finite-horizon setting, the result of \citet{fischer2024admissible} (see Theorem~2.1 therein) that every coherent online true-discovery procedure can be improved by an online closed-testing procedure. 

We remark that, in general, the local logical closure need not capture all the logical conclusions that can be reported locally. Indeed, at query $I$, it only uses reports $d_U$ for which $\cF_U\subseteq\cF_I$, although a report from another query may imply a conclusion that is itself $\cF_I$-measurable. For example, take $A=\{1,2\}$ and let $X_1,X_2$ be the coordinate maps on the full product $\Omega=\{0,1\}^2$, with $\cF_I=\sigma(X_i:i\in I)$ and $H_1=H_2$. The joint $\sigma$-field is strictly larger than either singleton $\sigma$-field. If $B\in\cF_{\{1\}}$ is a nontrivial level-$\alpha$ rejection event for this common null, the STDB defined by $d_{\{1,2\}}=2\mathbf1_B$ and zero singleton bounds satisfies $\cL d=d$, whereas $(\cG d)_{\{1\}}=\mathbf1_B$ is already local. This suggests first forming the global logical closure $\cG d$ and then retaining, at each query $I$, the greatest $\cF_I$-measurable minorant of $(\cG d)_I$, with comparisons understood $\cP$-quasi-surely. Whenever these minorants exist, they form a local STDB dominating $\cL d$. Note however that existence is non guaranteed: \Cref{ex:localisation-nonexistence} gives a monotone coordinate information structure for which a greatest local minorant fails to exist. Domination provides a general condition under which greatest local minorants exist. Indeed, under domination, quasi-sure comparisons can be expressed as almost-sure comparisons under a common reference probability, allowing localisation to be defined through conditional essential infima.

\section{Admissibility under dominated models}
\label{sec:dominated}

We now consider dominated statistical models, where the greatest local minorants discussed above are guaranteed to exist. This allows us to establish a different connection with closed testing: although a locally admissible STDB need not be closed, it agrees $\cP$-quasi-surely with the greatest local minorant of a globally admissible closed-testing procedure.
Throughout this section, suppose that $\cP$ is dominated by a $\sigma$-finite measure. 
By the Halmos--Savage lemma \citep[Theorem~A.78]{schervish1995theory}, a countable mixture $P_\star$ of members of $\cP$ dominates every $P\in\cP$. Its null sets are exactly the common null sets of $\cP$, so $\cP$-quasi-sure comparisons are equivalent to $P_\star$-almost-sure comparisons.

To extract the locally available conclusions of an unrestricted procedure, let $d$ be any STDB, not necessarily local. We define its \emph{greatest local minorant} $\Pi d$ by
$$
(\Pi d)_I=\operatorname*{ess\,inf}_{P_\star}(d_I\mid\cF_I)\,,
$$
where the conditional essential infimum is the greatest $\cF_I$-measurable random variable bounded above by $d_I$, $P_\star$-almost surely \citep{barron2003conditional}. Since $d_I$ takes values in $\{0,\ldots,|I|\}$, so does its conditional essential infimum, up to almost-sure equality. By construction, $\Pi d$ is local and satisfies $\Pi d\preceq_{\cP}d$, so it is also a valid STDB. Moreover, if $b$ is any local STDB satisfying $b\preceq_{\cP}d$, then each $b_I$ is an $\cF_I$-measurable minorant of $d_I$, and therefore $b\preceq_{\cP}\Pi d$. Thus, $\Pi d$ is the greatest local STDB dominated by $d$, up to quasi-sure equality. This characterisation also shows that $\Pi d$ does not depend, up to quasi-sure equality, on the particular choice of $P_\star$. 

For any local STDB $d$, we have $d\preceq_{\cP}\cL d\preceq_{\cP}\Pi(\cG d)$, since $\cL d$ is local and dominated by $\cG d$. Local admissibility therefore requires $d=_{\cP}\Pi(\cG d)$. To obtain a characterisation of local admissibility, we now consider the localisation of globally admissible procedures dominating $d$.
\begin{theorem}
\label{thm:dominated-representation}
Suppose that $\cP$ is dominated by a $\sigma$-finite measure. Every STDB admits a globally admissible dominator, and every local STDB admits a locally admissible dominator.

Moreover, for every local STDB $d$, there exists a globally admissible closed-testing procedure $c$ such that $d\preceq_{\cP}\Pi c$. In particular, every locally admissible STDB admits a representation $d=_{\cP}\Pi c$ for some globally admissible closed-testing procedure $c$.

More precisely, a local STDB $d$ is locally admissible if and only if $d=_{\cP}\Pi c$ for every globally admissible closed-testing procedure $c$ such that $d\preceq_{\cP}c$.
\end{theorem}

\begin{proof}
Appendix~\ref{app:dominated-existence} proves the existence of globally and locally admissible dominators.

Let $d$ be a local STDB, and choose a globally admissible STDB $a$ such that $d\preceq_{\cP}a$. By \cref{prop:global-closure}, $a\preceq_{\cP}\cG a$. Global admissibility therefore implies $a=_{\cP}\cG a$, so $c=\cG a$ is a globally admissible closed-testing procedure satisfying $d\preceq_{\cP}c$. Since $d$ is local, the defining property of $\Pi$ gives $d\preceq_{\cP}\Pi c$. If $d$ is locally admissible, this must be an equality.

Now suppose that $d$ is locally admissible, and let $c$ be any globally admissible closed-testing procedure satisfying $d\preceq_{\cP}c$. Again, $d\preceq_{\cP}\Pi c$, and local admissibility gives $d=_{\cP}\Pi c$.

Conversely, if $d$ is not locally admissible, there exists a local STDB $b$ such that $d\prec_{\cP}b$. By the preceding argument, some globally admissible closed-testing procedure $c$ satisfies $b\preceq_{\cP}\Pi c$. Thus $d\preceq_{\cP}c$ and $d\prec_{\cP}\Pi c$, contradicting the stated condition.
\end{proof}

The theorem shows that the local minorants of globally admissible closed-testing procedures form a complete class for local admissibility. Unlike the unrestricted setting, however, the local procedure $\Pi c$ need not itself be closed or coherent. Nor does the representation $d=_{\cP}\Pi c$ for a single globally admissible closed-testing procedure guarantee that $d$ is locally admissible: $\Pi c$ may still admit a strict local improvement, as \cref{ex:dominated-localisation-loss} in the Appendix shows. This explains why the characterisation requires equality for every such procedure dominating $d$. The result complements the local logical closure studied in the preceding section. Whereas $\cL d$ incorporates the logical implications of the bounds already reported by $d$, the representation through $\Pi c$ also allows for statistical improvements that are not implied by those bounds alone. It therefore goes beyond logical closure, while respecting the information restrictions imposed on each query.

The results so far address the first of the two questions posed in the introduction, establishing structural connections between admissibility and closed testing under query-dependent information restrictions. Under domination, they also provide a characterisation of local admissibility, which, however, presupposes knowledge of which closed-testing procedures are globally admissible. To obtain explicit criteria for both global and local admissibility, we now seek to exploit the specific structure of the statistical model. 

\section{E-values and weighted closed testing}
\label{sec:evalues}
An \emph{e-value} is the realised value of an \emph{e-variable}, a non-negative random variable whose expectation under its null hypothesis is at most one. E-values have found a growing range of applications in multiple testing, including false discovery rate control \citep{wang2022false}, familywise error control \citep{hartog2025familywise}, and simultaneous true-discovery inference \citep{vovk2023confidence}. They are particularly suited to closed testing, since weighted averages of e-variables remain e-variables under the corresponding intersection hypotheses, regardless of their dependence \citep{vovk2021evalues, wang2025merging, clerico2026merging}. This provides a natural class of intersection tests from which to construct simultaneous true-discovery bounds.

We consider a model in which the evidence for each hypothesis is summarised by a single e-value, and each null hypothesis imposes only the corresponding expectation constraint, without further assumptions on the marginal distributions or dependence among the e-values, as in \citep{xu2025bringing,sun2026admissibility}. We allow each query to use a prescribed subset of the observed e-values, as in the coordinate information structure of \cref{ex:query-statistics}. The particular structure of this model allows us to derive exact geometric characterisations of both global and local admissibility. To do so, we first establish that weighted closed-testing procedures and their localisations form complete classes for unrestricted and local inference, respectively. Notably, this reduction to closed testing is possible even though the model is non-dominated and the representation theorem of the preceding section does not apply.

\subsection{The e-value model}

Let $\Omega=[0,\infty)^A$ be equipped with its Borel $\sigma$-field, and let $\cP$ be the family of all Borel probability measures on $\Omega$. For each $i\in A$, write $X_i(x)=x_i$ for the $i$th coordinate projection, and consider the null hypothesis
\begin{equation}
\label{eq:evalue-null}
H_i=\{P\in\cP:\mathbb E_P[X_i]\leq1\}\,.
\end{equation}
Thus, under $H_i$, $X_i$ is an e-variable.  We make no  assumptions on the dependence among the coordinates. Unlike the models considered in the preceding section, this model is not dominated by any $\sigma$-finite measure. Indeed, every Dirac measure $\delta_x$, for $x\in\Omega$, belongs to $\cP$. For the same reason, $\cP$-quasi-sure comparisons coincide with pointwise comparisons.

We describe the information restrictions through a map $S:2^A\to2^A$, specifying which e-values are available at each query. Let
\begin{equation}
\label{eq:coordinate-information}
\cF_I=\sigma(X_j:j\in S(I))
\end{equation}
for every $I\subseteq A$. Hence, when answering query $I$, the procedure may use only the coordinates indexed by $S(I)$. The choice $S(I)=I$ yields query-wise locality, while $S(I)=A$ gives unrestricted information. No monotonicity assumption is imposed on $S$.  For $I\subseteq A$, let $x^I$ be the vector obtained from $x$ by setting all coordinates outside $B$ to zero.

\subsection{Weighted closed testing and localisation}

A natural way to test an intersection hypothesis $H_I$ is to combine the e-values indexed by $I$. Any weighted average with non-negative weights summing to one is itself an e-value under $H_I$, regardless of the dependence between the observations \citep{vovk2021evalues}. This is also the only admissible way to combine e-values without known dependence structure \citep{wang2025merging, clerico2026merging}. We therefore define the set of possible weights
\begin{equation}
\label{eq:weight-simplex}
\Delta_I=\left\{u\in\R_+^A:\supp(u)\subseteq I\,,\;\sum_{i\in I}u_i=1\right\}\,,
\end{equation}
for each non-empty $I\subseteq A$. $\Delta_I$ is simply the simplex of weights that can be assigned to the e-values in $I$. Write $\mathcal W=\prod_{\emptyset\neq I\subseteq A}\Delta_I$ for the collection of weight families, with one vector $w_I$ for each intersection hypothesis. Given $w\in\mathcal W$, define
\begin{equation}
\label{eq:weighted-intersection-tests}
\psi_I^w(x)=\mathbf 1_{\{w_I\cdot x\geq1/\alpha\}}
\end{equation}
for non-empty $I$, and $\psi_\emptyset^w\equiv0$. These form a family of level-$\alpha$ tests of the intersection hypotheses: for every non-empty $I$ and every $P\in H_I$, we have $\mathbb E_P[w_I\cdot X]\leq1$, so validity follows from Markov's inequality.

Applying closed testing to the family $\psi^w$ gives an STDB $d^w$, as in \eqref{eq:closed-testing}. This procedure uses the full vector of e-values, and hence need not be local. However, all the weights are non-negative, so each bound $d_I^w$ is non-decreasing in every coordinate of $x$. We can therefore obtain a local procedure by setting the e-values unavailable at each query to zero. More explicitly, define the localisation $\ell d^w$ by
\begin{equation}
\label{eq:weighted-local}
(\ell d^w)_I(x)=d_I^w(x^{S(I)})\,.
\end{equation}
The resulting bound depends only on the coordinates in $S(I)$ and is therefore $\cF_I$-measurable. Since $x^{S(I)}\leq x$ coordinatewise, we also have $(\ell d^w)_I(x)\leq d_I^w(x)$. Thus, $\ell d^w$ is a valid local STDB. This localisation has a direct interpretation in terms of the local minorants studied in the preceding section for the dominated model. For fixed values of the observed coordinates, setting all other coordinates to zero gives the smallest bound that $d^w$ can report. Indeed, monotonicity implies
\begin{equation}
\label{eq:weighted-fibre-minorant}
(\ell d^w)_I(x)=\min_{\substack{y\in[0,\infty)^A:\\y_{S(I)}=x_{S(I)}}}d_I^w(y)\,.
\end{equation}
Consequently, $\ell d^w$ is the greatest pointwise local minorant of $d^w$: if a local STDB $b$ satisfies $b_I\leq d_I^w$ pointwise for every $I$, then $b_I\leq (\ell d^w)_I$ pointwise as well. Localisation therefore plays the same order-theoretic role as the operator $\Pi$ in the dominated setting, but here it has an explicit expression and requires no dominating measure.

Weighted tests are useful not only because they are valid and easy to localise. In the present model, they form a complete class for testing intersection hypotheses: every valid level-$\alpha$ test can be improved to one of the form \eqref{eq:weighted-intersection-tests}, and each such weighted test is itself admissible. This is closely related to the characterisation of admissible e-merging functions as convex combinations of the input e-values and the constant one \citep{wang2025merging,clerico2026merging}. Here, however, we consider admissibility of rejection regions at a fixed level $\alpha$, rather than of e-variables themselves. The next result shows that, in the present model, weighted intersection tests form a minimal complete class for testing each intersection hypothesis at level $\alpha$.

\begin{proposition}
\label[proposition]{prop:weighted-tests}
For every non-empty $I\subseteq A$, every Borel test $\phi:\Omega\to\{0,1\}$ of $H_I$ at level $\alpha$ is pointwise dominated by $\psi_I^w$ for some $w_I\in\Delta_I$. Conversely, each weighted test $\psi_I^w$ is pointwise admissible among such tests.
\end{proposition}

\begin{proof}
Since $\phi$ is a level-$\alpha$ test of $H_I$, the function $\phi/\alpha$ is an e-variable for $H_I$. By the characterisation of e-variables for finitely constrained hypotheses (see Proposition 1 in \citealt{clerico2026sequential},  Proposition 6 in \citealt{clerico2024optimal}, or Theorem 3.1 in \citealt{larsson2026constraints}), there exist non-negative coefficients $(\lambda_i)_{i\in I}$ such that
$$\frac{\phi(x)}{\alpha}\leq 1+\sum_{i\in I}\lambda_i(x_i-1)$$
for every $x\in\Omega$. Evaluating at $x=0$ gives $s=\sum_{i\in I}\lambda_i\leq1$. If $s=0$, then $\phi\equiv0$ (since $\phi\leq \alpha$ and $\phi$ takes value in $\{0,1\}$) and any $w_I\in\Delta_I$ suffices. Otherwise, define $w_{I,i}=\lambda_i/s$ for $i\in I$ and extend $w_I$ by zero outside $I$. Whenever $\phi(x)=1$, we have
$$w_I\cdot x\geq 1+\frac{1/\alpha-1}{s}\geq\frac1\alpha\,.$$
Hence $\phi\leq\psi_I^w$ pointwise.

For the converse, suppose a valid test dominates $\psi_I^w$. By the first assertion, it is itself dominated by some weighted test $\psi_I^v$. For each $i$ with $w_{I,i}>0$, evaluating the inclusion of rejection regions at $x=e_i/(\alpha w_{I,i})$ (where $e_i$ is the $i$th canonical basis vector) gives $v_{I,i}\geq w_{I,i}$. Since both weight vectors are non-negative and sum to one, $v_I=w_I$. Therefore the intermediate test agrees with $\psi_I^w$, proving admissibility.
\end{proof}

The preceding proposition concerns individual intersection tests. We now show that weighted closed testing provides a complete class for simultaneous true-discovery bounds. In particular, every STDB can be dominated by a weighted closed-testing procedure, regardless of whether the original procedure is coherent or closed. More importantly, this reduction remains possible under information restrictions: every local STDB can be dominated by the localisation of a weighted closed-testing procedure. Thus, to study global and local admissibility, it suffices to consider weighted closed-testing procedures and their localisations, respectively.

\begin{theorem}
\label{thm:weighted-complete-class}
Every  STDB in the present e-value setting is pointwise dominated by a weighted closed-testing procedure $d^w$. Moreover, if the STDB is local, it is also pointwise dominated by the corresponding localisation $\ell d^w$.
\end{theorem}

\begin{proof}
Let $d$ be a Borel STDB, and consider its canonical intersection tests $\varphi_N^d$ from \eqref{eq:canonical-tests}. For each non-empty $N$, \cref{prop:weighted-tests} provides $w_N\in\Delta_N$ with $\psi_N^w\geq\varphi_N^d$. Since $A$ is finite, these weights define a family $w\in\mathcal W$. The corresponding closed-testing procedure satisfies $d^w\geq\cG d\geq d$ pointwise.

Now suppose that $d$ is local. Then $d_I(x)=d_I(x^{S(I)})$ for every $I$ and $x$. Consequently, $(\ell d^w)_I(x)=d_I^w(x^{S(I)})\geq d_I(x^{S(I)})=d_I(x)$, as required.
\end{proof}

The above result does not characterise admissibility: we have established a complete class, but not the minimal complete class. Characterising global and local admissibility is the object of the next two sections.

\section{Global admissibility for weighted closed testing}
\label{sec:global-admissibility}

The complete-class result of the preceding section allows us to restrict attention to weighted closed-testing procedures when studying global admissibility. However, the admissibility of each weighted intersection test does not guarantee that the resulting STDB is admissible. The reason is that closed testing uses these tests jointly: to reject an intersection hypothesis $H_I$, all tests associated with intersections containing $I$ must reject. If the weight of a larger intersection is supported on $I$, it can also serve as the weight at $I$. Such a replacement can improve the bounds when the original test at $I$ fails even though all its strict supersets reject. We first describe when one weighted closed-testing procedure dominates another, and then use this comparison to characterise global admissibility.

For every non-empty $I\subseteq A$, let
\begin{equation}
\label{eq:effective-weighted-tests}
r_I^w(x)=\mathbf 1_{\{d_I^w(x)>0\}}=\min_{K\supseteq I}\psi_K^w(x)\,.
\end{equation}
Thus, $r_I^w$ records whether closed testing rejects $H_I$, rather than whether its individual test $\psi_I^w$ rejects. These effective tests determine the entire procedure, since
$$d_I^w(x)=\min_{J:\,r_J^w(x)=0}|I\setminus J|\,,$$
where $r_\emptyset^w\equiv0$. Consequently, domination between closed-testing procedures can be studied through the implications among their effective tests, which can be directly translated in terms of the respective weights.

\begin{lemma}
\label[lemma]{lem:global-domination}
For $w,v\in\mathcal W$, the procedure $d^v$ dominates $d^w$ pointwise if and only if, for every non-empty $N\subseteq A$,
\begin{equation}
\label{eq:global-domination}
v_N\in\conv\left\{w_K:K\supseteq N\,,\;\supp(w_K)\subseteq N\right\}\,,
\end{equation}
where the support of a vector is the set of indices corresponding its non-null components.
\end{lemma}
\begin{proof}
The procedure $d^v$ dominates $d^w$ if and only if $r_N^v\geq r_N^w$ for every $N\subseteq A$. This implies $\psi_N^v\geq r_N^w$ for every non-empty $N$, since $\psi_N^v\geq r_N^v$. Conversely, these inequalities give $\psi_K^v\geq r_K^w\geq r_N^w$ for every $K\supseteq N$. Taking the minimum over $K$ gives $r_N^v\geq r_N^w$. Thus, whenever all tests $\psi_K^w$ with $K\supseteq N$ reject, $\psi_N^v$ must also reject. For non-negative weight vectors summing to one, such an implication holds precisely when the weight vector of the implied test belongs to the convex hull of the others (see \cref{lem:geometric-implication}). Hence, $v_N\in\conv\{w_K:K\supseteq N\}$. As $v_N$ is supported on $N$ and all weights are non-negative, only vectors $w_K$ supported on $N$ can appear in such a convex combination. This gives \eqref{eq:global-domination}.
\end{proof}

The lemma above shows that changing an intersection weight need not weaken the resulting closed-testing procedure, provided the new weight is implied by those already used at that intersection and its supersets. In particular, a test for a larger intersection can constrain the choice of the test for $N$ when its weight vector assigns zero weight to every coordinate outside $N$. The next result identifies exactly when no strict improvement is possible.

\begin{theorem}
\label{thm:global-admissibility}
For every non-empty $N\subseteq A$ and $w\in\mathcal W$, define
$$\mathcal S_N(w)=\left\{w_K:K\supsetneq N\,,\;\supp(w_K)\subseteq N\right\}\,.$$
In the e-value model, an STDB $d$ is globally admissible if and only if $d=d^w$ for some $w\in\mathcal W$ satisfying
$w_N\in\conv\mathcal S_N(w)$
for every non-empty $N\subseteq A$ with $\mathcal S_N(w)\neq\emptyset$.
\end{theorem}

The proof is in Appendix~\ref{app:global-admissibility}. The condition characterising admissibility has a natural interpretation. If $\mathcal S_N(w)$ is empty, no restriction is imposed on $w_N$. Otherwise, admissibility requires $w_N$ to lie in the convex hull of the strict-superset weights in $\mathcal S_N(w)$. Their simultaneous rejection then already implies the rejection of $\psi_N^w$, so the latter imposes no additional restriction on the conclusions of closed testing.

In particular, the condition is automatically satisfied when every $w_N$ assigns strictly positive weight to all indices in $N$, since $\mathcal S_N(w)$ is then empty for every $N$. This is a sufficient, but not necessary, condition. 

\begin{example}
\label[example]{ex:global-inadmissibility}
Let $A=\{1,2,3\}$, and choose $w_A=(1,0,0)$ and $w_{\{1,2\}}=(1/2,1/2,0)$, with arbitrary valid weights at the other intersections. Here $\mathcal S_{\{1,2\}}(w)=\{w_A\}$, but $w_{\{1,2\}}\neq w_A$, so the condition in \cref{thm:global-admissibility} fails. Replacing $w_{\{1,2\}}$ by $w_A$ gives a dominating procedure. The improvement is strict at $x=(1/\alpha,0,0)$: the test for $A$ rejects there, whereas the original test for $\{1,2\}$ does not, preventing closed testing from reporting any discovery in $\{1,2\}$. After the replacement, the effective test for $\{1,2\}$ rejects. Thus, individually admissible intersection tests can nevertheless produce an inadmissible closed-testing procedure.
\end{example}

The characterisation in \cref{thm:global-admissibility} also yields an explicit way to construct a globally admissible dominator of any weighted closed-testing procedure, by adjusting the weights in decreasing order of intersection size.

\begin{corollary}
\label[corollary]{cor:global-completion}
For every $w\in\mathcal W$, there exists $u\in\mathcal W$ such that $d^u\geq d^w$ and $d^u$ is globally admissible. Such a family $u$ can be constructed as follows. Enumerate the non-empty subsets of $A$ as $N_1,\dots,N_m$, in decreasing order of cardinality, and initialise $u^{(0)}=w$. For $j=1,\dots,m$, obtain $u^{(j)}$ from $u^{(j-1)}$ by updating only the weight at $N_j$: if there exists $K\supsetneq N_j$ with $\supp(u_K^{(j-1)})\subseteq N_j$, choose any such $K$ and set $u_{N_j}^{(j)}=u_K^{(j-1)}$; otherwise, set $u_{N_j}^{(j)}=u_{N_j}^{(j-1)}$. Let $u=u^{(m)}$. In particular, every STDB in the e-value model has a globally admissible weighted closed-testing dominator.
\end{corollary}

\begin{proof}
By construction, for each non-empty $N$, the vector $u_N$ equals $w_L$ for some $L\supseteq N$ and is supported on $N$. Hence $u_N$ satisfies \eqref{eq:global-domination} relative to $w$, and \cref{lem:global-domination} gives $d^u\geq d^w$. Moreover, whenever some strict-superset weight $u_K$ is supported on $N$, the construction makes $u_N$ equal to such a weight. Thus $u$ satisfies the condition in \cref{thm:global-admissibility}, so $d^u$ is globally admissible. The last assertion follows from \cref{thm:weighted-complete-class}.
\end{proof}

Combining \Cref{thm:weighted-complete-class} and \Cref{cor:global-completion}, we obtain a complete class for local STDBs: every local STDB is dominated by the localisation $\ell d^u$ of some globally admissible weighted closed-testing procedure $d^u$. 
\section{Local admissibility of weighted closed testing}
\label{sec:local-admissibility}

We now turn to the characterisation of local admissibility. Since localisation discards the coordinates unavailable at each query, different weight families may induce the same local STDB, even when their unrestricted procedures differ. We therefore compare localised procedures through geometric profiles rather than their weights directly. These profiles will allow us to characterise both local domination and admissibility.

\subsection{Geometric characterisation}
For every non-empty $I\subseteq A$ and $1\leq k\leq|I|$, define
\begin{equation}
\label{eq:local-threshold-family}
\mathcal T_{I,k}=\{N\subseteq A:|I\setminus N|<k\}\,.
\end{equation}
By closed testing and the definition of localisation, we have $(\ell d^w)_I(x)\geq k$ if and only if $w_N\cdot x^{S(I)}\geq1/\alpha$ for every $N\in\mathcal T_{I,k}$, where $x^{S(I)}$ is obtained from $x$ by setting all coordinates outside $S(I)$ to zero. Thus, only the truncated weights $w_N^{S(I)}$ matter. If $S(I)=\emptyset$, the test for $A$ always accepts at $x^{S(I)}=0$, so the local bound at $I$ is identically zero.

To compare localised procedures, we need to characterise implications between the linear inequalities defining their threshold events. In the proof of \cref{lem:global-domination}, the geometric implication criterion reduced to convex-hull membership because all weight vectors summed to one. Here, however, the truncated weights $w_N^{S(I)}$ need not sum to one, so this simplification is no longer valid. The general criterion requires enlarging the convex hull by the non-negative orthant, reflecting the non-negativity of the e-values (see \Cref{lem:geometric-implication}). We therefore define
\begin{equation}
\label{eq:local-upper-polyhedra}
\mathcal U_{I,k}(w)=\conv\{w_N^{S(I)}:N\in\mathcal T_{I,k}\}+\R_+^{S(I)}\,,
\end{equation}
where $\R_+^{S(I)}$ denotes the non-negative vectors supported on $S(I)$. We call
$$\mathfrak U(w)=\bigl(\mathcal U_{I,k}(w)\bigr)_{I\subseteq A,k=1\dots |I|}$$
the \emph{geometric profile} of $\ell d^w$. The next lemma shows that this profile characterises local domination.

\begin{lemma}
\label[lemma]{lem:local-domination}
For $w,v\in\mathcal W$, we have $\ell d^v\geq\ell d^w$ if and only if
\begin{equation}
\label{eq:profile-domination}
\mathcal U_{I,k}(v)\subseteq\mathcal U_{I,k}(w)
\end{equation}
for every non-empty $I\subseteq A$ and $1\leq k\leq|I|$. Consequently, $\ell d^v=\ell d^w$ if and only if $\mathfrak U(v)=\mathfrak U(w)$.
\end{lemma}

The proof is in Appendix~\ref{app:local-admissibility}.

By \cref{thm:weighted-complete-class}, to study local admissibility it suffices to compare localised weighted procedures. For $w\in\mathcal W$, define the set of dominating weight families
\begin{equation}
\label{eq:dominators-polytope}
\mathcal V(w)=\{v\in\mathcal W:\ell d^v\geq\ell d^w\}\,.
\end{equation}

By \cref{thm:weighted-complete-class}, the procedure $\ell d^w$ is locally admissible if and only if every $v\in\mathcal V(w)$ induces the same local bounds. It suffices to check a single point in the relative interior of $\mathcal V(w)$.

\begin{theorem}
\label{thm:local-admissibility}
A local STDB $d$ is locally admissible if and only if $d=\ell d^w$ for some $w\in\mathcal W$ such that
$$\mathfrak U(\bar v)=\mathfrak U(w)\,,$$
where $\bar v$ is any point in $\relint\mathcal V(w)$.
\end{theorem}

Appendix~\ref{app:local-admissibility} proves this criterion and the following sufficient condition for local admissibility when the full query observes all e-values.

\begin{corollary}
\label[corollary]{cor:positive-weights}
Suppose that $S(A)=A$ and $w_{N,i}>0$ for every non-empty $N\subseteq A$ and every $i\in N$. Then $\mathcal V(w)=\{w\}$. Consequently, $\ell d^w$ is locally admissible, while $d^w$ is globally admissible.
\end{corollary}

\subsection{Example: uniform weighting}
\label{sec:follow-up-panel}

Suppose a laboratory screens $|A|$ compounds against a common control. For each compound $i\in A$, it reports an e-value $x_i$ for the null hypothesis that the compound does not increase the mean response. A second laboratory receives a subset $I$ of compounds selected for follow-up, together with the corresponding e-values. It wishes to verify a lower bound on the number of active compounds in $I$. This gives $S(I)=I$, while simultaneous validity allows the first laboratory to select $I$ using the full screen.

Assign weight $w_{N,i}=1/|N|$ to each $i\in N$ at every non-empty $N\subseteq A$. The corresponding intersection test rejects $H_N$ whenever $\sum_{i\in N}x_i\geq |N|/\alpha$. Applying closed testing to these tests gives the (unrestricted) bound $d^w$, as in \citet{vovk2023confidence}. Since the weights are positive on each intersection and $S(A)=A$, \cref{cor:positive-weights} gives global admissibility of $d^w$ and local admissibility of $\ell d^w$ in the e-value model.

For these equal weights, closed testing admits a simple computational shortcut that also makes the effect of locality explicit. Rather than checking all intersection hypotheses, the bound for a given $I$ can be computed by sorting the e-values in $I$ and taking a single sum over its complement. Order the e-values in $I$ as $x_{(1:I)}\leq\cdots\leq x_{(|I|:I)}$. For $1\leq k\leq |I|$, put $q=|I|-k+1$. Then
$$d_I^w(x)\geq k\;\Longleftrightarrow\;\sum_{j=1}^{q}x_{(j:I)}+\sum_{i\notin I}\min\{x_i,1/\alpha\}\geq(|A|-k+1)/\alpha\,.$$
Indeed, closed testing requires $\sum_{i\in N}(x_i-1/\alpha)\geq0$ for every $N$ containing at least $q$ members of $I$. Among intersections containing exactly $q$, the smallest sum uses the $q$ smallest e-values in $I$ and all outside e-values below $1/\alpha$. If this sum is non-negative, each remaining e-value in $I$ is at least $1/\alpha$, so adding further members of $I$ preserves rejection. The second sum in the display is therefore all the information needed from outside $I$, for every $k$. Localisation sets that sum to zero, so $d^w$ dominates $\ell d^w$ pointwise.

To make everything more concrete, consider a simple numerical example with three compounds. Let $\alpha=0.05$. Suppose the observed e-values are $x=(26,31,36)$ and that the two compounds with the largest e-values are selected, giving $I=\{2,3\}$. We first compute the local bound $(\ell d^w)_I(x)$, which uses only $x_2=31$ and $x_3=36$. For $k=1$, the criterion above gives $q=2$, so at least one discovery is certified because $31+36=67\geq60$. For $k=2$, however, we have $q=1$ and the criterion becomes $31\geq40$, which fails. Thus $(\ell d^w)_I(x)=1$: using only the e-values in $I$, we can certify at least one active compound, but not both.
Now consider the unrestricted bound $d_I^w(x)$, which can also use the e-value $x_1=26$ of the excluded compound. For $k=2$, the criterion becomes
$$31+\min\{26,20\}=51\geq40\,.$$
Hence $d_I^w(x)=2$: using the full data, we can certify that both selected compounds are active. Since $d^w$ dominates $\ell d^w$ pointwise and the improvement is strict at this example, the locally admissible procedure $\ell d^w$ is globally inadmissible.
This locally admissible procedure also violates coherence. Indeed, when the queried set is $A$, all three e-values are available, and the criterion with $k=3$ gives $26\geq20$. Thus $(\ell d^w)_A(x)=3$, whereas $(\ell d^w)_I(x)=1$. This violates the coherence inequality $(\ell d^w)_A(x)\leq(\ell d^w)_I(x)+|A\setminus I|$, since $3>1+1$.

\section{Discussion}
\label{sec:discussion}

Our results show that the classical connection between admissibility, coherence, and closed testing becomes more delicate when the information available to a procedure depends on the queried set. In particular, locally admissible procedures need not be coherent, or even weakly coherent, and therefore need not be closed. Nevertheless, closed testing continues to play an important structural role. Under domination, every locally admissible STDB can be represented as the greatest local minorant of a globally admissible closed-testing procedure. In the e-value model, an analogous representation holds through the localisation of weighted closed-testing procedures, which form a complete class under the coordinate information restriction that we consider. At the same time, localisation need not preserve admissibility: a globally admissible procedure may admit a strict improvement after localisation. These results suggest that closed testing remains a useful starting point for studying local admissibility, although the resulting local procedures must be assessed in their own right.

An important question is how far these structural results extend beyond the settings considered here. Our representation results rely either on domination or on the particular structure of the e-value model, and it would be interesting to identify more general conditions under which similar complete-class results can be obtained. The framework also encompasses online multiple testing, where information restrictions arise from the sequential arrival of observations. In this setting, \citet{fischer2024admissible} establish further connections between admissibility, closed testing, and anytime-valid inference, and develop concrete sequential procedures, with coherence as a hypothesis of their closed-testing representation theorem. Extending such constructive results to more general query-dependent settings would be a natural direction for future work. More broadly, the notion of locality considered here is not specific to simultaneous true-discovery bounds. Recent developments in closure principles and admissibility for other multiple-testing criteria \citep{xu2025bringing,sun2026admissibility} suggest investigating whether analogous information restrictions can be incorporated into the study of procedures controlling the false discovery rate or more general error criteria.

Finally, our characterisations identify classes of procedures that cannot be uniformly improved, but leave open the problem of choosing among them. In the e-value setting, for instance, we characterise admissibility in terms of the intersection weights, without providing a general recipe for selecting these weights. Such a choice may depend on the alternatives of interest, the subsets for which informative bounds are most important, and the information available at each query. Developing procedures that exploit this structure while retaining local admissibility is therefore a separate problem. Another related question is how to quantify the loss of information incurred by localisation, and whether this loss can be reduced through a suitable choice of weights or information structure. These questions are particularly relevant in applications involving independent verification, decentralised inference, or the selection of subsets for further investigation, where information restrictions arise naturally and may be an essential part of the inferential problem.

\section*{Acknowledgements}

This work was supported by JST ASPIRE (JPMJAP2329), JST FOREST (JPMJFR216I), and JSPS KAKENHI (25K23133). The authors acknowledge the assistance of ChatGPT in formalising part of the ideas and proofs presented in this work.

\bibliographystyle{apalike}
\bibliography{ref}
\newpage
\appendix
\section{Appendix}

\subsection{Existence of admissible dominators under domination}
\label{app:dominated-existence}

\begin{proof}[Proof of existence in \cref{thm:dominated-representation}]
Let $\mathcal D$ denote either the class of all STDBs or the class of all local STDBs, and fix $d\in\mathcal D$. With the reference probability $P_\star$ from Section~\ref{sec:dominated}, put $S(b)=\sum_{I\subseteq A}\mathbb E_{P_\star}[b_I]$ for $b\in\mathcal D$. This functional is bounded above by $\sum_{I\subseteq A}|I|$. If $c$ strictly dominates $b$, then $c_I-b_I$ is non-negative $P_\star$-almost surely for every $I$, and $P_\star(c_I>b_I)>0$ for some $I$. Hence $S(c)>S(b)$.

Starting with $b^{(0)}=d$, choose recursively a procedure $b^{(n+1)}\in\mathcal D$ dominating $b^{(n)}$ such that
$$S(b^{(n+1)})\geq\sup\bigl\{S(c)\,:\,c\in\mathcal D\,,\;b^{(n)}\preceq_{\cP}c\bigr\}-2^{-n}\,.$$
Such a choice is possible at every step since $b^{(n)}$ belongs to its own set of dominators.

For each $I\subseteq A$, set $b_I=\sup_{n\geq0}b_I^{(n)}$. This countable supremum takes values in $\{0,\ldots,|I|\}$ and is $\cF_I$-measurable in the local case. Outside a single $P_\star$-null set, $b_I^{(n)}\uparrow b_I$ for every $I$. Thus, for each $P\in\cP$, the simultaneous coverage events $\{b_I^{(n)}\leq|I\setminus N^P|\text{ for all }I\subseteq A\}$ decrease $P$-almost surely to the corresponding event for $b$. By continuity from above, the latter has probability at least $1-\alpha$. Hence $b\in\mathcal D$ and $d\preceq_{\cP}b$.

If $c\in\mathcal D$ dominates $b$, then it dominates every $b^{(n)}$. By construction, $S(c)\leq S(b^{(n+1)})+2^{-n}\leq S(b)+2^{-n}$ for every $n$. Letting $n\to\infty$ gives $S(c)\leq S(b)$, so the domination cannot be strict. Thus $b$ is an admissible dominator of $d$ in the chosen class.
\end{proof}

\subsection{Geometric preliminaries}

We first establish the geometric implication criterion used in the characterisations of global and local domination.

\begin{lemma}
\label[lemma]{lem:geometric-implication}
Let $a_1,\ldots,a_m,b\in\R_+^p$, with $m\geq1$, and let $c>0$. The implication
$$a_j\cdot x\geq c\text{ for all }j=1,\ldots,m\quad\Longrightarrow\quad b\cdot x\geq c$$
holds for every $x\in\R_+^p$ if and only if
$$b\in\conv\{a_1,\ldots,a_m\}+\R_+^p\,.$$
If all these vectors have coordinate sum one, this reduces to $b\in\conv\{a_1,\ldots,a_m\}$.
\end{lemma}

\begin{proof}
Suppose first that $b\in\conv\{a_1,\ldots,a_m\}+\R_+^p$. Then we can write $b=\sum_{j=1}^m\lambda_j a_j+r$, where $\lambda_j\geq0$, $\sum_{j=1}^m\lambda_j=1$, and $r\in\R_+^p$. Whenever $x\in\R_+^p$ satisfies $a_j\cdot x\geq c$ for every $j$, we have
$$b\cdot x=\sum_{j=1}^m\lambda_j(a_j\cdot x)+r\cdot x\geq c\,.$$

Conversely, suppose that $b$ does not belong to the closed convex set $\conv\{a_1,\ldots,a_m\}+\R_+^p$. By strict separation, there exists $z\in\R^p$ such that
$$z\cdot b<\inf_{u\in\conv\{a_1,\ldots,a_m\}+\R_+^p}z\cdot u\,.$$
Since this set is closed under addition of non-negative vectors, the separating vector $z$ must be non-negative. Consequently,
$$0\leq z\cdot b<\min_{1\leq j\leq m}z\cdot a_j\,.$$
In particular, the minimum on the right-hand side is strictly positive. Setting $x=cz/\min_j(z\cdot a_j)$, we obtain $x\in\R_+^p$ such that $a_j\cdot x\geq c$ for every $j$, while $b\cdot x<c$. Thus, the implication fails.

Finally, if all the vectors have coordinate sum one, any representation $b=\sum_{j=1}^m\lambda_j a_j+r$ as above forces $\sum_{i=1}^p r_i=0$. Since $r$ is non-negative, we have $r=0$, proving the last assertion.
\end{proof}

\subsection{Proof of the global admissibility characterisation}
\label{app:global-admissibility}

\begin{proof}[Proof of \cref{thm:global-admissibility}]
By \cref{thm:weighted-complete-class}, every globally admissible STDB coincides with a weighted closed-testing procedure. It therefore suffices to show that, for any $w\in\mathcal W$, the procedure $d^w$ is globally admissible if and only if $w_N\in\conv\mathcal S_N(w)$ for every non-empty $N\subseteq A$ such that $\mathcal S_N(w)\neq\emptyset$.

Suppose first that this condition fails for some non-empty $N\subseteq A$. Choose $K\supsetneq N$ such that $\supp(w_K)\subseteq N$, and let $v\in\mathcal W$ be obtained from $w$ by replacing $w_N$ with $w_K$, leaving all other weights unchanged. By \cref{lem:global-domination}, we have $d^v\geq d^w$.

To show that this domination is strict, observe that
$$w_N\notin\conv\{w_L:L\supsetneq N\}\,.$$
Indeed, since $w_N$ is supported on $N$ and all weights are non-negative, any convex representation of $w_N$ using strict-superset weights could only involve weights supported on $N$. Such a representation would contradict $w_N\notin\conv\mathcal S_N(w)$.

By \cref{lem:geometric-implication}, there consequently exists $x\in\R_+^A$ such that $w_L\cdot x\geq1/\alpha$ for every $L\supsetneq N$, while $w_N\cdot x<1/\alpha$. At this observation, $\psi_N^w(x)=0$, so $d_N^w(x)=0$. Under the modified weights, the test for $N$ rejects, since $v_N=w_K$, and all tests associated with strict supersets of $N$ also reject. Hence $d_N^v(x)>0$, proving that $d^w$ is not globally admissible.

Conversely, suppose that $w_N\in\conv\mathcal S_N(w)$ whenever $\mathcal S_N(w)\neq\emptyset$, and let $v\in\mathcal W$ satisfy $d^v\geq d^w$. We show by descending induction on $|N|$ that $r_N^v=r_N^w$ for every non-empty $N\subseteq A$, where the effective tests $r_N^w$ are defined in \eqref{eq:effective-weighted-tests}.

For $N=A$, \cref{lem:global-domination} implies $v_A=w_A$, so the claim holds.

Now fix a non-empty proper subset $N$ of $A$, and suppose that $r_K^v=r_K^w$ for every $K\supsetneq N$. Recall that
$$r_N^w=\min\left\{\psi_N^w,\min_{K\supsetneq N}r_K^w\right\},$$
and similarly for $v$.

If $\mathcal S_N(w)=\emptyset$, then \cref{lem:global-domination} forces $v_N=w_N$. Together with the induction hypothesis, this gives $r_N^v=r_N^w$.

Otherwise, the assumed condition and \cref{lem:global-domination} imply that both $w_N$ and $v_N$ belong to $\conv\mathcal S_N(w)$. Consider any observation $x$. If some strict-superset effective test does not reject under $w$, then, by the induction hypothesis, the same holds under $v$. Consequently, $r_N^v(x)=r_N^w(x)=0$.

If instead all strict-superset effective tests reject under $w$, then $w_K\cdot x\geq1/\alpha$ for every $K\supsetneq N$. Since both $w_N$ and $v_N$ are convex combinations of such strict-superset weights, both $\psi_N^w(x)$ and $\psi_N^v(x)$ equal one. By the induction hypothesis, all strict-superset effective tests also reject under $v$, and hence $r_N^v(x)=r_N^w(x)=1$.

This completes the induction. Since the effective tests determine the entire closed-testing procedure, we obtain $d^v=d^w$.

Finally, let $b$ be any STDB dominating $d^w$. By \cref{thm:weighted-complete-class}, there exists $v\in\mathcal W$ such that $d^v\geq b\geq d^w$. The preceding argument gives $d^v=d^w$, and therefore $b=d^w$. Thus $d^w$ is globally admissible.
\end{proof}

\subsection{Proofs of the local admissibility results}
\label{app:local-admissibility}

\begin{proof}[Proof of \cref{lem:local-domination}]
Domination holds precisely when, for every $I$ and $k$, the threshold inequalities defining $(\ell d^w)_I(x)\geq k$ imply those defining $(\ell d^v)_I(x)\geq k$. By \cref{lem:geometric-implication}, this is equivalent to $v_N^{S(I)}\in\mathcal U_{I,k}(w)$ for every $N\in\mathcal T_{I,k}$. Since $\mathcal U_{I,k}(w)$ is convex and closed under addition of non-negative vectors supported on $S(I)$, these conditions are equivalent to \eqref{eq:profile-domination}. Applying the result in both directions gives the characterisation of equality.
\end{proof}

We next establish two auxiliary results. The first concerns the set of dominating weight families defined in \eqref{eq:dominators-polytope}.

\begin{lemma}
\label[lemma]{lem:dominators-polytope}
For every $w\in\mathcal W$, the set $\mathcal V(w)$ is a non-empty compact convex polytope.
\end{lemma}

\begin{proof}
Non-emptiness follows from $w\in\mathcal V(w)$. By \cref{lem:local-domination}, membership in $\mathcal V(w)$ is equivalent to the conditions
$$v_M^{S(I)}\in\mathcal U_{I,k}(w)$$
for every non-empty $I\subseteq A$, every $1\leq k\leq|I|$, and every $M\in\mathcal T_{I,k}$.

By the definition of $\mathcal U_{I,k}(w)$, each such condition is equivalent to the existence of non-negative coefficients $(\lambda_N^{I,k,M})_{N\in\mathcal T_{I,k}}$ satisfying $\sum_{N\in\mathcal T_{I,k}}\lambda_N^{I,k,M}=1$ and
$$\sum_{N\in\mathcal T_{I,k}}\lambda_N^{I,k,M}w_{N,j}\leq v_{M,j}$$
for every $j\in S(I)$.

Together with the simplex constraints defining $\mathcal W$, these conditions determine a compact convex polytope in an extended finite-dimensional space. Its projection onto the weight coordinates is exactly $\mathcal V(w)$. Since a linear image of a compact convex polytope is again a compact convex polytope, the claim follows.
\end{proof}

The second auxiliary result concerns the vertices of the upper polyhedra that constitute the geometric profile of a localised procedure.

\begin{lemma}
\label[lemma]{lem:upper-polyhedron-vertices}
Let $B$ be a non-empty finite subset of $\R_+^p$, and let $U=\conv B+\R_+^p$. Every vertex of $U$ belongs to $B$. Moreover,
$$U=\conv\bigl(\operatorname{vert}(U)\bigr)+\R_+^p\,,$$
where $\operatorname{vert}(U)$ denotes the set of vertices of $U$.
\end{lemma}

\begin{proof}
Let $q$ be a vertex of $U$, and write $q=b+r$ for some $b\in\conv B$ and $r\in\R_+^p$. If $r\neq0$, then $q$ is the midpoint of the two distinct points $b$ and $b+2r$, both belonging to $U$. This contradicts the assumption that $q$ is a vertex. Hence $r=0$, so $q\in\conv B$.

Since $\conv B\subseteq U$, the point $q$ must also be a vertex of $\conv B$. As $B$ is finite, this implies $q\in B$.

For the second assertion, observe that the recession cone of $U$ is $\R_+^p$, which is pointed. The vertex-recession representation of a pointed polyhedron therefore gives the desired equality.
\end{proof}

\begin{proof}[Proof of \cref{thm:local-admissibility}]
By \cref{thm:weighted-complete-class}, every locally admissible STDB coincides with $\ell d^w$ for some $w\in\mathcal W$. It therefore suffices to prove the criterion for an arbitrary $w\in\mathcal W$. By \cref{lem:dominators-polytope}, the set $\mathcal V(w)$ is a non-empty compact convex polytope, so its relative interior is non-empty. Let $\bar v\in\relint\mathcal V(w)$.

If $\ell d^w$ is locally admissible, then $\ell d^{\bar v}=\ell d^w$, since $\bar v\in\mathcal V(w)$. By \cref{lem:local-domination}, this implies $\mathfrak U(\bar v)=\mathfrak U(w)$.

Conversely, suppose that $\mathfrak U(\bar v)=\mathfrak U(w)$. We show that every $v\in\mathcal V(w)$ satisfies $\mathfrak U(v)=\mathfrak U(w)$.

Fix $v\in\mathcal V(w)$. Since $\bar v$ belongs to the relative interior of $\mathcal V(w)$, there exist $u\in\mathcal V(w)$ and $\lambda\in(0,1)$ such that
$$\bar v=\lambda v+(1-\lambda)u\,.$$
Indeed, if $v\neq\bar v$, a sufficiently short continuation of the segment from $v$ through $\bar v$ remains in $\mathcal V(w)$, while the case $v=\bar v$ is immediate.

Now fix a non-empty $I\subseteq A$ and $1\leq k\leq|I|$, and let $q$ be any vertex of $\mathcal U_{I,k}(w)$. By assumption, $\mathcal U_{I,k}(\bar v)=\mathcal U_{I,k}(w)$. Hence, by \cref{lem:upper-polyhedron-vertices}, there exists $M\in\mathcal T_{I,k}$ such that $\bar v_M^{S(I)}=q$. Restricting the convex representation of $\bar v$ to the coordinates of the weight vector indexed by $M$ that belong to $S(I)$, we obtain
$$q=\lambda v_M^{S(I)}+(1-\lambda)u_M^{S(I)}\,.$$

Since both $v$ and $u$ belong to $\mathcal V(w)$, \cref{lem:local-domination} gives
$$v_M^{S(I)},u_M^{S(I)}\in\mathcal U_{I,k}(w)\,.$$
As $q$ is a vertex of $\mathcal U_{I,k}(w)$ and $\lambda\in(0,1)$, both vectors must equal $q$. In particular, $v_M^{S(I)}=q$, so $q\in\mathcal U_{I,k}(v)$.

We have thus shown that every vertex of $\mathcal U_{I,k}(w)$ belongs to $\mathcal U_{I,k}(v)$. Since the latter set is convex and closed under addition of non-negative vectors supported on $S(I)$, \cref{lem:upper-polyhedron-vertices} implies
$$\mathcal U_{I,k}(w)\subseteq\mathcal U_{I,k}(v)\,.$$
The reverse inclusion follows from $v\in\mathcal V(w)$ and \cref{lem:local-domination}. Consequently, $\mathcal U_{I,k}(v)=\mathcal U_{I,k}(w)$.

Since $I$, $k$ and $v$ were arbitrary, we conclude that $\mathfrak U(v)=\mathfrak U(w)$ for every $v\in\mathcal V(w)$. By \cref{lem:local-domination}, this is equivalent to $\ell d^v=\ell d^w$ for every $v\in\mathcal V(w)$.

Finally, suppose that a local STDB $b$ dominates $\ell d^w$. By \cref{thm:weighted-complete-class}, there exists $v\in\mathcal W$ such that $\ell d^v\geq b\geq\ell d^w$. Thus $v\in\mathcal V(w)$, and the preceding argument gives $\ell d^v=\ell d^w$. Hence $b=\ell d^w$, proving local admissibility.

Since the argument applies to any $\bar v\in\relint\mathcal V(w)$, the choice of the relative-interior point does not affect the characterisation.
\end{proof}

\begin{proof}[Proof of \cref{cor:positive-weights}]
By strict positivity of the weights and finiteness of $A$, there exists $\delta>0$ such that $w_{N,i}\geq\delta$ for every non-empty $N\subseteq A$ and every $i\in N$.

Let $v\in\mathcal V(w)$, and fix a non-empty $N\subseteq A$. Choose $L>1/(\alpha\delta)$. For each $i\in N$, define an observation $x^{(i)}\in\R_+^A$ by
$$x_j^{(i)}=\begin{cases}1/(\alpha w_{N,i}) & \text{if }j=i,\\ 0 & \text{if }j\in N\setminus\{i\},\\ L & \text{if }j\notin N.\end{cases}$$

At this observation, the intersection test $\psi_N^w$ rejects at equality. Moreover, for every intersection $K$ containing at least one index $j\notin N$, we have $w_K\cdot x^{(i)}\geq w_{K,j}L\geq\delta L>1/\alpha$, so $\psi_K^w$ also rejects.

Consequently, every non-rejected intersection is a proper subset of $N$, and therefore
$$d_A^w(x^{(i)})>|A\setminus N|\,.$$

Since $S(A)=A$, localisation leaves the full-query bounds unchanged, so $(\ell d^w)_A=d_A^w$ and $(\ell d^v)_A=d_A^v$. The assumption $v\in\mathcal V(w)$ therefore gives $d_A^v(x^{(i)})>|A\setminus N|$.

If $\psi_N^v(x^{(i)})=0$, then the intersection $N$ would appear in the minimum defining $d_A^v(x^{(i)})$, giving $d_A^v(x^{(i)})\leq|A\setminus N|$, a contradiction. Hence $\psi_N^v(x^{(i)})=1$. Since $v_N$ is supported on $N$, this implies
$$\frac{v_{N,i}}{\alpha w_{N,i}}=v_N\cdot x^{(i)}\geq1/\alpha\,,$$
and thus $v_{N,i}\geq w_{N,i}$.

Repeating this argument for every $i\in N$ and recalling that both weight vectors have coordinate sum one, we obtain $v_N=w_N$. Since $N$ was arbitrary, we conclude that $v=w$. Together with $w\in\mathcal V(w)$, this proves $\mathcal V(w)=\{w\}$.

Local admissibility follows from \cref{thm:local-admissibility}. Global admissibility follows from \cref{thm:global-admissibility}, since strict positivity of the weights implies $\mathcal S_N(w)=\emptyset$ for every non-empty $N\subseteq A$.
\end{proof}

\subsection{Counterexamples for localisation}

\begin{example}[A global logical closure without a greatest local minorant]
\label[example]{ex:localisation-nonexistence}
Let $\Omega=\R^2$ with its Borel $\sigma$-field and choose a Borel set $E\subseteq\R^2$ whose first-coordinate projection $S$ is non-Borel. Such a set exists because $\R$ has an analytic non-Borel subset, and every analytic subset of $\R$ is the projection of a Borel subset of $\R^2$ \citep[Theorem~14.2 and Exercise~14.3]{kechris1995classical}. Take $\cP=\{\delta_\omega\,:\,\omega\in\Omega\}$, so quasi-sure comparisons are pointwise. This model is non-dominated because a $\sigma$-finite measure can give positive mass to only countably many singletons. Let $A=\{1,2\}$, let $\cF_I=\sigma(X_i:i\in I)$ for the coordinate maps, and set $H_1=H_2=\{\delta_\omega\,:\,\omega\in E\}$.

Define $d_A=2\mathbf1_{E^c}$ and set every other bound to zero. This local procedure has simultaneous coverage one, since both hypotheses are true on $E$ and both are false on $E^c$. Each singleton sees only its own coordinate, hence $\cL d=d$. On $E$ every configuration is compatible with $d$, while on $E^c$ the only compatible true-null set is $\emptyset$. Thus $(\cG d)_{\{1\}}=\mathbf1_{E^c}$.

A local report at $\{1\}$ has the form $\mathbf1_C(X_1)$ for a Borel set $C\subseteq\R$. It lies below $(\cG d)_{\{1\}}$ precisely when $C\subseteq\R\setminus S$. For every $x\notin S$, the choice $C=\{x\}$ extends to a local STDB below $\cG d$ by taking the other reports from $d$. A greatest local minorant would have to dominate all of these reports, forcing its set $C$ to equal $\R\setminus S$. This contradicts the Borel measurability of $C$.
\end{example}

\begin{example}[A globally admissible test with an improvable local minorant]
\label[example]{ex:dominated-localisation-loss}
Let $A=\{1\}$, let $\cP$ consist of all laws on $\Omega=\{0,1\}^2$, and let $H_1=\{P_0\}$, where under $P_0$ the coordinate maps $X,Y$ are independent Bernoulli variables with success probability $\alpha$. The model is dominated by counting measure. Allow the singleton query to observe only $X$. The unrestricted report $c_{\{1\}}=Y$ is a closed-testing procedure of size $\alpha$. It is globally admissible because any strict improvement adds at least one atom to its rejection event, and $P_0$ gives every atom positive mass.

Each fibre of $X$ contains an outcome with $Y=0$. Since $\cP$ contains every point mass, $(\Pi c)_{\{1\}}=0$ everywhere. The local report $b_{\{1\}}=X$ has size $\alpha$ and strictly dominates $\Pi c$.
\end{example}

\begin{example}[Loss of admissibility with query-wise e-values]
\label[example]{ex:weighted-localisation-loss}
Take $A=\{1,2,3\}$ and $S(I)=I$. Write $e_i$ for the $i$th coordinate vector. Take $w_{\{i\}}=e_i$ for each $i$ and set
$$w_A=(e_1+e_2+e_3)/3\,,\; w_{\{1,2\}}=e_2\,,\; w_{\{1,3\}}=e_1\,,\; w_{\{2,3\}}=e_3\,.$$
By \cref{thm:global-admissibility}, $d^w$ is globally admissible. Indeed, $w_A$ has full support, so there is no strict-superset weight supported on a pair. Any weight supported on a singleton $\{i\}$ already equals $e_i$.

Form $v$ by changing only the weight at $\{1,2\}$ to $(e_1+e_2)/2$. To prove $\ell d^v\geq\ell d^w$, fix a query $I$ and a threshold $1\leq k\leq |I|$ attained by $(\ell d^w)_I(x)$. By \eqref{eq:local-threshold-family}, it suffices to check the changed test when $\{1,2\}\in\mathcal T_{I,k}$. For $k=1$, this requires $I\subseteq\{1,2\}$. The test for $A$ rejects at $x^I$, and $v_{\{1,2\}}\cdot x^I=(x^I_1+x^I_2)/2\geq w_A\cdot x^I$, so the changed test rejects as well. For $k\geq2$, both $\{1,2\}$ and $\{1,3\}$ belong to $\mathcal T_{I,k}$, since each omits only one index from $A$. Their original tests require $x^I_2\geq1/\alpha$ and $x^I_1\geq1/\alpha$. Taking the average gives $v_{\{1,2\}}\cdot x^I\geq1/\alpha$, as required.

At $I=\{1,2\}$ and $x=(3/\alpha,0,0)$ the original pair test has value zero, so $(\ell d^w)_I(x)=0$. The new pair test and the test for $A$ both reject, while the singleton test for $\{2\}$ has value zero. Hence $(\ell d^v)_I(x)=1$. This gives a strict local improvement even though the full query observes every coordinate.
\end{example}

\end{document}